\documentclass[10pt,a4paper,reqno]{amsart}
\usepackage[T1]{fontenc}
\usepackage{lmodern}
\usepackage{amsmath,amssymb,amsthm}
\usepackage{graphicx}
\usepackage{microtype}
\usepackage[hidelinks]{hyperref}
\hypersetup{
  pdftitle={Tropical zeta functions of polytopes with rational facet normals},
  pdfauthor={Mikhail Shkolnikov},
  pdfkeywords={tropical wave fronts, zeta functions, polytopes, stringy Chern classes}
}

\newtheorem{theorem}{Theorem}
\newtheorem{conjecture}[theorem]{Conjecture}
\theoremstyle{definition}
\newtheorem{definition}[theorem]{Definition}

\newcommand{\R}{\mathbb R}
\newcommand{\Z}{\mathbb Z}
\newcommand{\C}{\mathbb C}
\newcommand{\dist}{\mathcal F_\Omega}
\DeclareMathOperator{\vol}{vol}
\DeclareMathOperator*{\Res}{Res}

\title[Tropical zeta functions of polytopes]{Tropical zeta functions of polytopes\\
with rational facet normals}
\author{Mikhail Shkolnikov}
\address{Institute of Mathematics and Informatics, Bulgarian Academy of Sciences,
Acad. G. Bonchev St., Bl. 8, 1113 Sofia, Bulgaria}
\email{m.shkolnikov@math.bas.bg}
\date{December 2026}

\begin{document}

\begin{abstract}
For a convex polytope in dimension $n$ with rational facet normals,
the tropical zeta function extends meromorphically to the complex plane.
All poles are simple and belong to $\{0,\ldots,n-1\}$. Their residues
are the coefficients of the polynomial giving the lattice surface area
of the tropical wave front for small positive times. We introduce
zeta functions of the lower-dimensional skeleta, with multiplicities
given by the normal cones, and express their residues in terms of
stringy Chern classes. In the plane the relation between the perimeter
and the weighted number of vertices yields a converse. The pole
condition characterizes polygons with rational slopes.
\end{abstract}

\maketitle

\section{How to propagate a wave front}

Start with a disc and let its boundary propagate inwards. In Euclidean
geometry it bounds a smaller disc. In the geometry of this note it
bounds a polygon at every positive time before the collapse. There is
no first polygon. Each is preceded by one with more sides.

It is permissible to arrive late for this experiment. We take the
polygon as we find it, declare it to be the initial domain and set
the clock to zero. The subsequent motion is unaltered. This is the form of Huygens'
principle we shall use.

To describe the motion, equip $\R^n$ with its usual lattice and
write $N=(\Z^n)^*$ for its dual. A \emph{primitive} covector $u\in N$,
one with relatively prime coordinates, serves as a unit conormal.
In time $t$ the half-space
$\langle u,x\rangle\ge b$ becomes
\[
                  \langle u,x\rangle\ge b+t.
\]
For instance, in one unit of time the lines $x=0$ and $x+y=0$
advance Euclidean distances $1$ and $1/\sqrt 2$, respectively.
Mark off on either line the interval between two consecutive lattice
points. In both cases the interval sweeps out one unit of area.

Let $\Omega\subset\R^n$ be a convex body, that is, a compact convex
set with nonempty interior. Move all its supporting half-spaces with
primitive integral normals according to this rule and intersect the
results. We call the whole remaining body $\Omega_t$ the
\emph{tropical wave front} at time~$t$~\cite{KLS,MS}.

For $0\ne u\in N$ put
\[
  c_u=-\min_{y\in\Omega}\langle u,y\rangle,\qquad
  \ell_u(x)=c_u+\langle u,x\rangle .
\]
The \emph{tropical distance series} gives the time at which the moving
boundary reaches $x\in\Omega$. Thus
\[
  \dist(x)=\inf_{0\ne u\in N}\ell_u(x),\qquad
  \Omega_t=\{x\in\Omega:\dist(x)\ge t\},\qquad T=\max_\Omega\dist .
\]
Since $\ell_{mu}=m\ell_u$ for positive integers $m$, it suffices to
take the infimum over primitive covectors. We call $T$ the final time.

For $0<t<T$ the front is a polytope with rational facet normals
\cite[\S2.2]{KLS}. Its support numbers need not be rational.

Indeed, $\dist$ vanishes on $\partial\Omega$. At a boundary point
use simultaneous Diophantine approximation to find nonzero lattice
covectors arbitrarily close to positive multiples of a supporting
inward normal. The error in the supporting affine function there is
bounded by the error in the covector times the diameter of $\Omega$.
In the interior,
$\ell_u(x)\ge\|u\|\operatorname{dist}(x,\partial\Omega)$.
Thus only finitely many inequalities can be active near the compact
set $\Omega_t\subset\Omega^\circ$.

Huygens' principle now reads $(\Omega_t)_h=\Omega_{t+h}$.
For $0<t<t+h<T$ the inclusion from left to right follows from the
defining inequalities. Conversely, minimize $u\in N\setminus\{0\}$
on $\Omega_t$. At a minimizing vertex write $u=\sum_i b_i u_i$
with $b_i\ge0$ and $u_i$ the primitive inward normals to the incident
facets. At that vertex $t\le\ell_u\le\sum_i b_i\ell_{u_i}=t\sum_i b_i$.
Hence $\sum_i b_i\ge1$. On $\Omega_{t+h}$ the value of $u$ therefore
exceeds its minimum on $\Omega_t$ by at least $h$.

The \emph{tropical caustic} is the corner locus of $\dist$ in $\Omega^\circ$.
In the plane the moving vertices trace it out up to the final locus.

\section{The tropical zeta integral}

The tropical zeta function of Kalinin, Lupercio and Shkolnikov
\cite{KLS} is
\begin{equation}\label{eq:zeta}
  Z_\Omega(s)=\int_{\Omega^\circ}\dist(x)^{s-n}\,dx ,
                    \qquad \operatorname{Re}s>n-1 .
\end{equation}
The unit cube has volume one. Absolute convergence follows from
$\dist\ge\operatorname{dist}(\,\cdot\,,\partial\Omega)$ and the $O(t)$
volume of the inner boundary layer of width $t$. Indeed, contraction
by $1-t/r$ about the center of an inscribed ball of radius $r$ clears
this layer.

For a $d$-face $F$ with rational direction space
$V_F=\operatorname{span}(F-F)$ put
\[
   \vol_{\Z}(F)=\frac{\vol_d(F)}{\operatorname{covol}(V_F\cap\Z^n)} .
\]
The numerator is Euclidean volume. A point has lattice volume one.
Write $P(t)$ for the sum of the lattice volumes of the facets of
$\Omega_t$. A facet with primitive normal $u$ moves at Euclidean speed
$1/\|u\|$, and $\|u\|$ is the covolume of $u^\perp\cap\Z^n$.
Consequently the Mellin formula~\cite[Proposition~2.5]{KLS} reads
\begin{equation}\label{eq:mellin}
        Z_\Omega(s)=\int_0^T t^{s-n}P(t)\,dt .
\end{equation}
The formula, proved there for $\operatorname{Re}s>n$, holds throughout
the half-plane in~\eqref{eq:zeta}. Indeed, $P(t)$ is bounded by the
Euclidean surface area of $\Omega_t$, hence by that of $\Omega$.

In the plane every length entering~\eqref{eq:mellin} is the length
of a straight edge. Where, in the example of the disc, has the curvature
gone? For a $C^3$ boundary with curvature $\kappa>0$, the rightmost
pole is $2/3$. Its residue is a universal multiple of the equiaffine
length $\int_{\partial\Omega}\kappa^{1/3}\,d\ell$, where $d\ell$
is Euclidean arc length~\cite[Theorem~3.6 and \S3.1]{KLS}.

Under the same local hypotheses, Calderon~\cite[Theorem~1]{Cal}
continues the boundary series of a periodic convex curve to
$\operatorname{Re}s>1/3$. The only possible pole in this half-plane
besides $2/3$ is at~$1/2$.

Dmitrii~Korshunov has communicated to me an argument giving
meromorphic continuation to $\C$ for real-analytic boundaries of
positive curvature in the plane. It does not locate the poles.
For smooth positively curved boundaries in higher dimensions,
Nikita~Kalinin has communicated to me a residue formula involving
affine surface area, as anticipated in~\cite[Remark~3.7]{KLS}.

For polytopes with rational facet normals the rightmost pole $n-1$
and its residue, the lattice surface area, were already known
\cite[\S2.2, Remark~3.7 and Theorem~A.6]{KLS}.

Thus, for the disc of \S1, resetting the clock at any positive time
before collapse leaves the motion unchanged and moves the rightmost
pole from $2/3$ to~$1$.

To my knowledge the following is the first description of all the
poles and residues for this class of polytopes in arbitrary dimension.

\section{The poles}

\begin{theorem}\label{thm:poles}
Let $\Omega\subset\R^n$ be a polytope with nonempty interior and
rational facet normals. For some $\varepsilon>0$ one has
\[
       P(t)=\sum_{j=0}^{n-1}a_jt^j\qquad(0<t<\varepsilon).
\]
The function $Z_\Omega$ extends meromorphically to $\C$. Its poles are
simple and lie in $\{0,\ldots,n-1\}$. The residues are
\[
       \Res_{s=n-1-j}Z_\Omega(s)=a_j,\qquad 0\le j\le n-1.
\]
In particular $a_0=P(0)>0$. Conversely, in dimension two, a convex
body for which $s(s-1)Z_\Omega(s)$ extends to an entire function
is a polygon with rational slopes.
\end{theorem}

\begin{proof}[Proof of the direct assertion]
We need \emph{one} finite set of normals for all $t$ down to zero.
We recall Batyrev's argument for the Fine interior~\cite[Remark~3.10]{Bat},
since $\Omega_t=t\,\operatorname{Fine}(t^{-1}\Omega)$ for $t>0$.

The inward normal cone at each vertex $v$ of $\Omega$ is rational
polyhedral. By Gordan's lemma its lattice points form a finitely
generated monoid. Let $H$ be the union of the Hilbert bases of these
cones. If $u=u_1+\cdots+u_m$ is a sum of Hilbert basis elements in
one such cone, then
\[
     \ell_u(x)=\langle u,x-v\rangle=\sum_{i=1}^m\ell_{u_i}(x).
\]
All summands are nonnegative on $\Omega$. Since the cones cover the
dual space, $\dist=\min_{u\in H}\ell_u$ on $\Omega$. Thus $\Omega_t$
is cut out by the inequalities $\ell_u(x)\ge t$ for $u\in H$,
which include the translated facet inequalities.

Each choice of $n$ independent normals gives a candidate vertex
affine in $t$. Testing these against the inequalities requires only
the signs of finitely many affine functions. Thus the normal fan
is constant between finitely many critical times. On each such
interval triangulate each face by pulling in a fixed vertex order.
In a lattice basis of the direction space, the volume of a $d$-simplex
is $1/d!$ times the absolute determinant of $d$ affine edge vectors.
The sign is constant. Thus the lattice volume of a $d$-face is a
polynomial in $t$ of degree at most~$d$.

For $u\in H$ translate $\Omega_t\cap\{\ell_u=t\}$ back to
$\{\ell_u=0\}$ by $-tu/\|u\|^2$. Its indicator converges almost
everywhere in that hyperplane to the indicator of
$\Omega\cap\{\ell_u=0\}$. Indeed, away from the other supporting
hyperplanes the signs of the remaining inequalities stabilize.
The sections are uniformly bounded. Summing over $H$ and applying
dominated convergence gives $a_0=P(0)$.

Choose $\varepsilon$ in the first interval of constancy of the fan.
Splitting~\eqref{eq:mellin} there gives
\[
 Z_\Omega(s)=\sum_{j=0}^{n-1}
      a_j\frac{\varepsilon^{s-n+1+j}}{s-n+1+j}
       +\int_\varepsilon^T t^{s-n}P(t)\,dt .
\]
Since $\varepsilon>0$, the integral is entire. The sum gives the residues.
\end{proof}

\section{Faces of higher codimension}

How should we count the vertices of a moving polygon? A vertex
traces an edge of the caustic. If the primitive inward normals to
its two sides are $u,v$, the tropical weight of this edge is the lattice
length of $[u,v]$. We can read the same number in the normal cone.

Let $u,v$ be the primitive facet normals at a codimension-two face
of $\Omega_t$, $0<t<T$, and let $x$ lie in its relative interior.
If $w=au+bv$ is a nonzero lattice covector with $a,b\ge0$, then
\[
  t\le\ell_w(x)\le a\ell_u(x)+b\ell_v(x)=(a+b)t .
\]
Thus the triangle with vertices $0,u,v$ has no lattice points off
its base $[u,v]$ other than the origin. By Pick's formula in the
lattice of its plane, twice its lattice area equals the lattice length
of the base. If this number is $m$, the transverse toric singularity
is of type $A_{m-1}$, with $m=1$ the smooth case. This recovers the
particle weights of~\cite[Proposition~12.1]{MS}.

\begin{definition}\label{def:higher}
Let $\Omega$ be a convex body and let $1\le k\le n$, $d=n-k$.
For a $d$-face $F$ of $\Omega_t$, let $u_1,\ldots,u_r$ be the
primitive ray generators of its inward normal cone $\sigma_F$.
Give $F$ multiplicity
\[
 m(F)=k!\,\vol_N\bigl(\operatorname{conv}(0,u_1,\ldots,u_r)\bigr),
\]
where volume is measured in $N\cap\operatorname{span}_{\R}\sigma_F$.
The \emph{tropical zeta function of codimension $k$} is given by
\begin{equation}\label{eq:higher}
   P_k(t)=\sum_{\substack{F\text{ a face of }\Omega_t\\ \dim F=d}}
             m(F)\vol_{\Z}(F),\qquad
   Z_\Omega^{(k)}(s)=\int_0^T t^{s-d-1}P_k(t)\,dt
\end{equation}
wherever the integral converges absolutely.
\end{definition}

Every facet has weight one. Thus $P_1=P$ and
$Z_\Omega^{(1)}=Z_\Omega$. The shift in~\eqref{eq:higher} gives the
same homogeneity in every codimension,
$Z_{\lambda\Omega}^{(k)}(s)=\lambda^s Z_\Omega^{(k)}(s)$ for $\lambda>0$,
since $(\lambda\Omega)_t=\lambda\Omega_{t/\lambda}$.

For a polytope with rational facet normals the weights are constant
while the fan is fixed. As before, the integral converges for
$\operatorname{Re}s>d$ and continues meromorphically to $\C$.
The only possible poles are simple, at $s=d-j$ for $0\le j\le d$,
with residue the coefficient of $t^j$ in the initial polynomial for $P_k$.

\subsection*{Stringy Chern classes}
On an open interval where the normal fan $\Sigma$ is fixed, each
vertex moves at constant velocity $w$. Differentiating
$\ell_u(x(t))=t$ gives $\langle u,w\rangle=1$ for every incident
facet. Since $n$ independent integral normals determine $w$, it is
rational. The primitive ray generators of each maximal cone thus lie
at height one for a rational linear functional. In other words, the
projective toric variety $X$ of $\Sigma$ is $\mathbb Q$-Gorenstein.

Let $D_u$ denote the invariant divisors and put
\[
    L=\sum_{u\in\Sigma(1)}c_u[D_u],\qquad
    A=\sum_{u\in\Sigma(1)}[D_u]=-K_X ,
\]
identifying a ray with its primitive generator. The class of
$\Omega_t$ in lattice units is $L-tA$. Write $c_k^{\rm str}(X)$
for the codimension-$k$ component of the stringy Chern class, defined
independently by Aluffi and by de Fernex, Lupercio, Nevins and
Uribe~\cite[Introduction]{dFLNU}.
By Batyrev and Schaller~\cite[Theorems~3.2 and~3.5]{BS}, this is
the sum of the classes of the corresponding orbit closures with
coefficients $m(F)$. The volume formula~\cite[\S13.4]{CLS} gives
\[
   P_k(t)=\frac{1}{d!}\int_X (L-tA)^d\cap c_k^{\rm str}(X).
\]
The integral denotes the degree of the zero-cycle. Real support
numbers are allowed by continuity. For a polytope with rational
facet normals take the fan for \emph{small positive} $t$. Then
\begin{equation}\label{eq:chern}
   \Res_{s=d-j} Z_\Omega^{(k)}(s)
     =\frac{(-1)^j}{j!(d-j)!}
        \int_X L^{d-j}A^j\cap c_k^{\rm str}(X).
\end{equation}
This fan may refine the normal fan of $\Omega$. Giving every face
weight one instead would yield the Chern--Schwartz--MacPherson class
by Ehlers' formula~\cite{Alu}. For a smooth fan the two conventions
agree.

\subsection*{Edges in dimension three}
If $\Omega$ is Delzant, the primitive inward normals at each vertex
form a lattice basis. Hence the Hilbert bases above introduce no new
rays and the fan is unchanged for small $t$. In dimension three the
initial slope of the total lattice length of the edges is
\[
     P_2'(0+)=-\int_X c_1(TX)c_2(TX)
             =-24\chi(X,\mathcal O_X)=-24
\]
by Hirzebruch--Riemann--Roch and the vanishing of higher cohomology
of $\mathcal O_X$. See also~\cite[p.~387]{DDP}. Thus the residue of
$Z_\Omega^{(2)}$ at the origin is $-24$.

Consider the octahedron $|x|+|y|+|z|\le1$. Its front is
$(1-t)\Omega$, since $\dist=1-|x|-|y|-|z|$. Each of its twelve
edges has lattice length $1-t$ and transverse type $A_1$. We get
\[
       P_2(t)=24(1-t),\qquad
       Z_\Omega^{(2)}(s)=\frac{24}{s(s-1)} .
\]
Counting each edge once would give half the residue.

The number $24$ is not universal. In the tetrahedron
$x,y,z\ge0$, $x+y+2z\le2$, all six edges have weight one, but the
top vertex moves with velocity $(1,1,-3/2)$. Indeed the translated
facet inequalities give
$\Omega_t=(t,t,t)+(1-5t/2)\Omega$. The sole extra Hilbert basis
element $(0,0,-1)$ gives $z\le1-t$, already implied by these
inequalities. The three base edges initially have lattice length two
and the other three length one. Thus $P_2(t)=9(1-5t/2)$ and the
residue at zero is $-45/2$.

\section{Edges and vertices in the plane}

We return to an arbitrary planar convex body. For this section only
let the subscript indicate the \emph{dimension} of the skeleton,
\[
   Z_1=Z_\Omega^{(1)}=Z_\Omega,\qquad
   Z_0=Z_\Omega^{(2)},\qquad M(t)=P_2(t).
\]
Thus $P(t)$ measures the edges and $M(t)$ counts the vertices with
their weights. Let $\ell$ be the lattice length of the final segment
$\Omega_T$, with $\ell=0$ if the front collapses to a point.

Between critical times the tropical Noether formula
\cite[Theorem~4.3 and the proof of Theorem~14.1]{MS} gives
\begin{equation}\label{eq:noether}
                    P'(t)=M(t)-12.
\end{equation}
Indeed, the two sums in that formula are the total vertex weight and
the sum of the rates of decrease of the edge lengths. The perimeter
is continuous across intermediate critical times. Each disappearing edge has length tending to zero. At the final
time the two sides of a collapsing strip each contribute $\ell$.
Thus $P(T-)=2\ell$.

Since normal rays can only disappear~\cite[Theorem~7.1]{MS}, there
are only finitely many changes on $[\delta,T)$ for $0<\delta<T$.
Integration of~\eqref{eq:noether} gives
\[
  \int_\delta^T M(t)\,dt=2\ell-P(\delta)+12(T-\delta).
\]
In particular $M$ is integrable. Multiply~\eqref{eq:noether}
by $t^{s-1}$ and integrate by parts. Since $P$ is bounded, we obtain
\begin{equation}\label{eq:planar}
  Z_0(s)=(1-s)Z_1(s)+\frac{12T^s}{s}+2\ell T^{s-1},
                          \qquad \operatorname{Re}s>1 .
\end{equation}
For the rectangle $[0,a]\times[0,b]$, $a>b$, one has $T=b/2$ and
$\ell=a-b$. The last term accounts for the two surviving sides.

\begin{proof}[Proof of the planar converse in Theorem~\ref{thm:poles}]
Suppose $s(s-1)Z_1(s)$ is entire. By~\eqref{eq:planar} so is
$sZ_0(s)$. We claim that for every real $s>0$,
\begin{equation}\label{eq:positive}
    T^{-s}Z_0(s)=\int_0^1 q^{s-1}M(Tq)\,dq .
\end{equation}
Indeed, the Taylor series of $T^{z-2}Z_0(2-z)$ at $z=0$ converges
for $|z|<2$. Its coefficients, computed using the integral at $s=2$, are
\[
     \frac{1}{j!}\int_0^1 q\,|\log q|^j M(Tq)\,dq\ge0 .
\]
For $0\le z<2$ monotone convergence sums the series under the
integral, proving~\eqref{eq:positive} with $s=2-z$.

If $\Omega$ is not a polygon with rational slopes, the number of
sides of $\Omega_t$ tends to infinity as $t\downarrow0$. Otherwise
the nested sets of normal rays would stabilize for small positive
$t$. Since $\Omega_t$ exhausts $\Omega^\circ$ as $t\downarrow0$,
passing to the limit in these finitely many facet inequalities
would give a polygon with rational slopes. Every weight is at
least one, so $M(t)\to\infty$. Given $B>0$, choose $0<\eta<1$ so
that $M(Tq)\ge B$ for $0<q<\eta$. Then
\[
       sT^{-s}Z_0(s)\ge B\eta^s\qquad(s>0).
\]
As $B$ is arbitrary, this contradicts regularity of $sZ_0(s)$ at zero
upon letting $s\downarrow0$.
\end{proof}

In particular a single side of irrational slope excludes the planar
pole profile. It is important here to allow a residue to vanish.
For instance, on a Delzant polygon the residue at zero is $-K_X^2$,
and nine successive toric blowups of $\mathbb P^2$ give $K_X^2=0$.

If one asks only for meromorphic continuation to $\C$, the answer
changes. Calderon and Korshunov have independently communicated
to me that for a polygon $\Omega$ such continuation is possible
precisely when each side has rational or quadratic irrational slope.
Quadratic irrational slopes give a more complicated pole profile.

\begin{conjecture}\label{conj:converse}
Let $\Omega\subset\R^n$ be a convex body, $n\ge3$. If $Z_\Omega$
extends meromorphically to $\C$ with all its poles simple and
contained in $\{0,\ldots,n-1\}$, then $\Omega$ is a polytope with
rational facet normals.
\end{conjecture}

\section*{Acknowledgments}

I thank Ernesto Lupercio for telling me of his earlier observation
relating stringy Chern classes to what he called \textquotedblleft jumps\textquotedblright{}
in this evolution. Kevin Calderon's work on polygons prompted me to
ask whether a single side of irrational slope excludes the planar pole
profile. I thank him, Nikita Kalinin, Dmitrii Korshunov and the
participants in the performance. To Grigory Mikhalkin, who encouraged
me to write this note on my own, I owe both thanks and an apology.

The Simons Foundation (grant \mbox{SFI-MPS-T-Institutes-00007697})
and the Ministry of Education and Science of the Republic of Bulgaria
(grant \mbox{DO1-239/10.12.2024}) supported this work.

\subsection*{The performance and the use of AI}
I wrote the first version of this note from memory in 49 minutes
while being filmed. One person kept time. Another watched me
and my immediate surroundings. Two followed the writing remotely.
A fifth watched those two. I used neither notes nor generative tools.
I had switched off the spellchecker. The service on which I wrote
the \LaTeX{} file recorded every edit.

We have, then, a complete history of the file. How much earlier would
we have had to start filming to obtain a history of the text?

I had talked to several AI systems and read their replies.
I had spoken to people who might in turn have read such texts,
knowingly or otherwise. I do not see how one could exclude these
influences, least of all in a public experiment. For me this was a
farewell to an epoch.

I had wanted to know even the bibliographical details by heart.
I forgot to state the conjecture.

The other participants read the draft and suggested corrections.
I was grateful to them. It was my turn to put in the corrections.
I could not bring myself to do it.

I gave the file, unchanged, to ChatGPT (OpenAI, Astra~6.3), together
with the references~\cite{Cal,KLS,MS} and the missing conjecture.
The draft contained the direct assertion, the idea of its proof,
the proposal to use lower-dimensional faces and the observation
about $-24$. ChatGPT rewrote the text, completed the proof, corrected
the exponent and the residues, chose the Mellin shift and supplied
the bibliography. The first revised PDF was ready about five minutes
after ChatGPT opened the file. The second version took about ten
minutes in all. I checked its mathematics.

I then suggested weighting edges according to their singularities.
ChatGPT proposed the normal-cone volumes and identified the connection
with stringy Chern classes. I asked for the planar identity and a
stronger conjecture. ChatGPT derived the identity and supplied the
proof of the planar converse.

For the opening I supplied an unpublished essay of mine, written
without AI assistance, which I have permission to reuse. Its edit
history is also available. About twelve minutes elapsed between
ChatGPT opening the essay and compiling the third version.
I intend to make all three versions available.

I hesitated a long time before adding the passages that follow.
The essay is unlikely to appear elsewhere. I wrote it in October.
It is only December, and to finish it in the same voice I should
already have to imitate myself.

I chose the passages and added to this disclosure, which ChatGPT
had drafted. At my request ChatGPT rewrote the opening, abridged and
revised the passages and edited this account. I take responsibility
for the text and its mathematics.

Ernesto called this a \textquotedblleft shout to the void\textquotedblright.
I should like to end it with a picture. ChatGPT made the drawing
and suggested its title, \emph{One Grain}.

\section{From an unfinished essay, October 2026}

Our primary objects of study are tropical wave fronts and the
caustics traced by their special points. In geometrical optics one
thinks of geodesics as the trajectories of light rays emanating from
a source. The points reached at a given time form a wave front,
which by Huygens' principle can itself be taken for the source.

A Riemannian metric gives a Euclidean structure on each tangent
space. A tropical structure gives a lattice of full rank. In
integral-affine coordinates this lattice and its dual are constant.
We may thus speak of a primitive conormal and use it to propagate
a plane wave.

There is something else we can do with the same two lattices. Taking
the fiberwise quotients of the tangent and cotangent bundles, we obtain
a pair of dual torus fibrations, familiar from the Strominger--Yau--Zaslow
picture of mirror symmetry.

If the total space is to have nonzero Euler characteristic, we have to allow singular fibers. Think of an
elliptic K3 surface with twenty-four nodal fibers. The base is a sphere.
Go round any one of the twenty-four marked points and the lattice
comes back to itself, though a basis of it need not.
Such a sphere occurs in Kontsevich and Soibelman's
construction of a non-Archimedean K3 surface~\cite{KoS}.

Consider now a plane angle with vertex at the origin. To see the
front at time $t>0$ it suffices to dilate the front at time one by
a factor of $t$. At time one every bounded side has integral lattice
length. A corner of weight $m$ corresponds to a toric singularity
of type $A_{m-1}$, the smooth case included.

Walk along the broken line, recording alternately the weight of a
corner and the length of a side. These integers determine the
angle up to a change of lattice coordinates~\cite[\S17]{MS}.
If both rays have rational slope, the list is finite. If just one
does, we know where to begin and never finish. If neither does,
there is no distinguished place to begin.
With a direction of traversal fixed, the doubly infinite sequence
is defined up to an even shift.

We were later told that our sequence already had a name.
Read on the sail of the dual cone, it is Oleg Karpenkov's
\emph{lattice length--sine sequence}~\cite{Kar}. The sail is the part
of the boundary of the convex hull of the nonzero lattice points of
the cone visible from the origin. We had come to
continued fractions by following the corners of a wave front.

The geometry of continued fractions, popularized by Karpenkov's
teacher Vladimir Arnold, goes back at least to Felix Klein. Alongside
it, in the work of Hermann Minkowski and Georgy Voronoi, the geometry
of numbers was taking shape.

Deeply influenced as we were by Arnold's work, views and practices,
we had brought together, quite unintentionally, several threads of
his legacy, among them symplectic geometry and integrable systems,
geometrical optics and singularity theory. Viro's patchworking,
one of the roots of tropical geometry,
takes us to yet another of Arnold's subjects, real algebraic geometry.

We have since acquired another reason for using the word
\emph{optics}. In the many-point limit, tropical relaxation leads
to the real Monge--Ampère equation~\cite{KLSS}. For universally
generic configurations of $N$ points in a fixed compact subset of
a bounded convex open set in the plane, the tropical roofs divided
by $\sqrt N$ converge uniformly as the empirical measures converge.
The limiting measure is the source in the Dirichlet problem with
zero boundary values. Equations of this type occur in the design
of reflectors, refractors and lenses. The complex Monge--Ampère
equation takes us back to mirror symmetry.

The first limit, historically, was a different one. We kept the
number of added grains fixed and let the mesh tend to zero~\cite{KaS}.
In the transport problem of Monge and Kantorovich we prescribe where
the mass is and where it has to go. In a sandpile we prescribe an
initial distribution and a local rule. A site with four or more
grains may topple, sending one grain to each of its four neighbors.
The toppling counts satisfy a least action principle. In the limit
on lattice polygons we find a graph minimizing a weighted length.
Yakov Eliashberg pointed out to us the analogy with Steiner's problem.

Some twelve years ago, at Grigory Mikhalkin's suggestion, Nikita
Kalinin and I, then his doctoral students, began to study sandpiles. The first
time we saw the caustic of a disc we were looking at a sandpile.

We put three grains at each lattice point of the disc. At the center
we added one.

\par\raggedbottom
\begin{center}
\includegraphics[width=.643\linewidth]{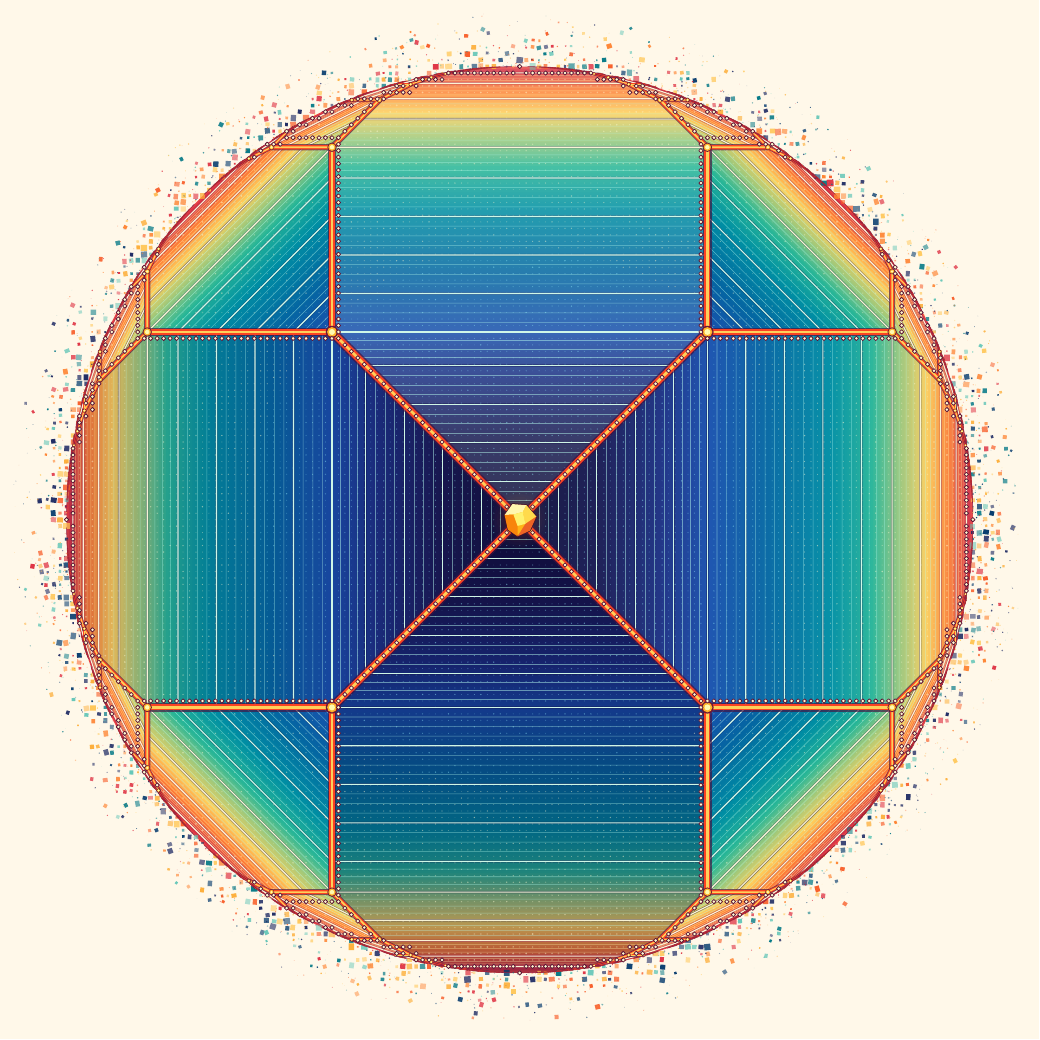}\par
\smallskip
\begin{minipage}{.92\linewidth}\small
\emph{One Grain.} Successive fronts of the disc, with the caustic in gold.
White diamonds mark sites left with fewer than three grains after
stabilization on $i^2+j^2\le70^2$. Grains leaving the disc are lost.
\end{minipage}
\end{center}

\end{document}